\documentclass[11pt]{amsart}
\usepackage[T1]{fontenc}
\usepackage{lmodern}
\usepackage[letterpaper,margin=1in]{geometry}
\usepackage{amsmath,amssymb,amsthm,microtype}
\usepackage{xcolor}
\usepackage[colorlinks=true,linkcolor=blue,citecolor=blue,urlcolor=blue]{hyperref}
\hypersetup{pdftitle={Admissible Schatten exponents for power-mean symmetric moduli},pdfauthor={Tamara Bottazzi and Cristian Conde},hidelinks}
\newcommand{\Mn}{\mathbb M_n}
\newcommand{\tr}{\operatorname{tr}}
\newcommand{\diag}{\operatorname{diag}}
\newcommand{\Mp}{M_p}

\newtheorem{theorem}{Theorem}[section]
\newtheorem{proposition}[theorem]{Proposition}
\newtheorem{lemma}[theorem]{Lemma}
\newtheorem{corollary}[theorem]{Corollary}
\theoremstyle{definition}
\newtheorem{conjecture}[theorem]{Conjecture}
\theoremstyle{remark}
\newtheorem{example}[theorem]{Example}
\newtheorem{remark}[theorem]{Remark}
\newtheorem{problem}[theorem]{Problem}
\numberwithin{equation}{section}

\title[Admissible exponents for symmetric moduli]{Admissible Schatten exponents for power-mean symmetric moduli}

\author{Tamara Bottazzi}
\address{Centro Interdisciplinario de Telecomunicaciones, Electr\'onica,
Computaci\'on y Ciencia Aplicada, Universidad Nacional de R\'io Negro,
S.C. de Bariloche (8400), Argentina; and Consejo Nacional de
Investigaciones Cient\'ificas y T\'ecnicas (CONICET), Argentina}
\email{tbottazzi@unrn.edu.ar}

\author{Cristian Conde}
\address{Instituto de Ciencias, Universidad Nacional de General
Sarmiento, Argentina; and Consejo Nacional de Investigaciones
Cient\'ificas y T\'ecnicas (CONICET), Argentina}
\email{cconde@campus.ungs.edu.ar}


\begin{document}
\begin{abstract}
For $1\leq p<\infty$, let
$M_p(X)=\bigl((|X|^p+|X^*|^p)/2\bigr)^{1/p}$ be the power-mean
symmetric modulus of a complex $n\times n$ matrix $X$. We study the set
$Q_n(p)$ of exponents $q$ for which $X\mapsto\|M_p(X)\|_q$ is a norm,
where $\|\cdot\|_q$ is the Schatten $q$-norm. For the arithmetic modulus
we determine it completely: $Q_2(1)=[1,4/3]$ and $Q_n(1)=\{1\}$ for
every $n\geq3$. We also show that the trace norm is the only Ky Fan norm
for which $X\mapsto\|M_1(X)\|$ is a norm. For $1<p<2$, we prove that
$Q_2(p)$ is a compact interval that contains $p$ and exponents larger
than $p$, and that $Q_n(p)$ is a finite union of compact intervals, whose
number is bounded uniformly in $p$.
\end{abstract}
\maketitle

\section{Introduction}\label{sec:introduction}

Let $\Mn$ denote the algebra of complex $n\times n$ matrices, let $I_n$
be its identity, and write $X^*$ for the adjoint of $X$. A matrix
$T\in\Mn$ is \emph{positive semidefinite}, written $T\geq0$, if
$\langle Tv,v\rangle\geq0$ for every $v\in\mathbb C^n$, and
\emph{positive definite}, written $T>0$, if it is also invertible. The
usual matrix modulus $|X|=(X^*X)^{1/2}$ represents the size of a matrix
by a positive semidefinite operator. For a nonnormal matrix, $|X|$ and
$|X^*|$ have the same eigenvalues but need not have the same spectral
subspaces. Averaging these two operators is therefore a natural way
to obtain a positive representative that treats $X$ and $X^*$
symmetrically. The question is whether this symmetrization preserves
the triangle inequality after a symmetric norm is applied.

A norm on $\Mn$ is called \emph{symmetric}, or \emph{unitarily
invariant}, if $\|UXV\|=\|X\|$ for all unitary matrices $U,V\in\Mn$.
A norm $\nu$ is called \emph{weakly unitarily invariant} if
$\nu(UXU^*)=\nu(X)$ for every unitary $U$. For $1\leq q<\infty$, the
Schatten $q$-norm is
\[
 \|X\|_q=(\tr|X|^q)^{1/q},
\]
where $\tr$ denotes the trace, and $\|X\|_\infty$ denotes the operator
norm of $X$. For $q=1$ one obtains the trace norm.

For $1\leq p<\infty$, the \emph{power-mean symmetric modulus} of
$X\in\Mn$ is
\begin{equation}\label{eq:modulus}
 M_p(X)=\left(\frac{|X|^p+|X^*|^p}{2}\right)^{1/p}.
\end{equation}
In particular,
$M_1$ is the arithmetic symmetric modulus and $M_2$ is the quadratic
symmetric modulus. If $X$ is normal, then $M_p(X)=|X|$ for every $p$.
For arbitrary $X$, the identities
\[
 M_p(\alpha X)=|\alpha|M_p(X),\qquad
 M_p(UXU^*)=UM_p(X)U^*,\qquad M_p(X^*)=M_p(X)
\]
hold for every scalar $\alpha$ and every unitary $U$, and $M_p(X)=0$
if and only if $X=0$. Thus, for any symmetric norm $\|\cdot\|$, the
functional $X\mapsto\|M_p(X)\|$ is homogeneous, definite and invariant
under unitary conjugation. Whether it is a norm depends entirely on the
triangle inequality.

Throughout the paper, for the Schatten norms we write
\[
 F_{p,q}(X)=\|M_p(X)\|_q, \qquad 1\leq p<\infty,\quad 1\leq q\leq\infty,
\]
so that $p$ specifies the symmetric modulus and $q$ the outer norm.

Bourin and Zhang formulated the following conjecture in their survey
on matrix triangle inequalities.

\begin{conjecture}[{Bourin--Zhang \cite[Conjecture~8.7]{BZ}}]
\label{conj:BZ}
For every $n\geq1$, $1\leq p<\infty$ and every symmetric norm
$\|\cdot\|$ on $\Mn$, the functional
\[
 X\longmapsto\|M_p(X)\|
\]
is a weakly unitarily invariant norm on $\Mn$. Equivalently,
\begin{equation}\label{eq:BZ-triangle}
 \|M_p(A+B)\|\leq\|M_p(A)\|+\|M_p(B)\|
 \qquad(A,B\in\Mn).
\end{equation}
\end{conjecture}

The known arithmetic and quadratic cases exhibit different behavior.
For $p=2$, Zhang \cite{Z} proved that, for every $A,B\in\Mn$, there
are unitaries $U,V\in\Mn$ such that
\[
 M_2(A+B)\leq UM_2(A)U^*+VM_2(B)V^*.
\]
Applying a symmetric norm gives \eqref{eq:BZ-triangle}, hence the
conjecture holds at $p=2$ for every symmetric norm
\cite[Corollary~6.5]{BZ}. For $p=1$, Zhang \cite{Z} exhibited real
$2\times2$ matrices for which \eqref{eq:BZ-triangle} fails in the
operator norm; see also \cite[Proposition~7.1]{BZ}. More recently, the
conjecture was disproved for every $p\neq2$, also in the operator norm,
in \cite{A1,Eriksson}. Related triangle-type inequalities for symmetric
and power moduli were obtained in \cite{Z,ZS,Alakhrass}.

These results leave open which Schatten norms are \emph{admissible} for a
fixed modulus exponent. The choice $q=p$ always is, since
\[
 F_{p,p}(X)=\|X\|_p\qquad(X\in\Mn),
\]
whereas for $p\neq2$ the operator-norm failure also excludes all
sufficiently large finite $q$ (Remark~\ref{rem:finite}). We therefore
study, for given $p$ and $n$, the set $Q_n(p)$ of all exponents $q$ for
which $F_{p,q}$ is a norm on $\Mn$. This is part of the broader problem
of finding triangle inequalities and optimal constants for the power-mean
symmetric moduli \cite[Problem~8.6]{BZ}.

The paper is organized as follows. Section~\ref{sec:counterexamples}
recalls the known failures and establishes the basic properties of the
sets $Q_n(p)$. Section~\ref{sec:gradient} contains a first-variation
obstruction for the arithmetic modulus $M_1$ and its consequences for Ky
Fan norms, Schatten norms and an optimal-constant problem of Zhang when
$n\geq3$. Section~\ref{sec:Qn} studies the structure of $Q_n(p)$: we
determine $Q_2(1)$, describe $Q_2(p)$ and $Q_n(p)$ for $1<p<2$, study
their behavior as $p\downarrow1$, and state some open questions.

\section{Known obstructions and admissible exponents}\label{sec:counterexamples}

We write $X\oplus Y$ for a direct sum and $0_k$ for the zero matrix of
size $k$. Functional calculus gives
\begin{equation}\label{eq:directsum}
 M_p(X\oplus Y)=M_p(X)\oplus M_p(Y),\qquad
 F_{p,q}(X\oplus0_k)=F_{p,q}(X).
\end{equation}
Thus a violation of the triangle inequality in $\Mn$ yields one in every
higher dimension.

The failure of Conjecture~\ref{conj:BZ} in the operator norm, for
every $p\neq2$, and in the Schatten $q$-norm for $q<p/2$ when $p>2$, has
been established with machine-checked Lean~4 proofs in the independent
note~\cite{A1}, and is also proved in
\cite[Theorem~1 and Proposition~1(a)]{Eriksson}. We recall these
statements and take them as our starting point.

\begin{theorem}[{\cite[Theorems~1 and~2]{A1};
\cite[Theorem~1 and Proposition~1(a)]{Eriksson}}]\label{thm:ext}
Let $n\geq2$.
\begin{enumerate}
\item For every $p\in[1,\infty)\setminus\{2\}$, the functional
$X\mapsto\|M_p(X)\|_\infty$ is not a norm on $\Mn$; that is, there exist
$A,B\in\Mn$ with
$\|M_p(A+B)\|_\infty>\|M_p(A)\|_\infty+\|M_p(B)\|_\infty$.
\item For every $p>2$ and every $1\leq q<p/2$, the functional
$X\mapsto\|M_p(X)\|_q$ is not a norm on $\Mn$. In particular, for every
$p>2$ the trace norm $(q=1)$ is excluded.
\end{enumerate}
\end{theorem}

For $p=1$, part~(1) is due to Zhang \cite{Z}. For $q=1$, part~(2) also
follows from \cite[Section~9.2]{Z}, where a real rank-one matrix
$Z\in\mathbb M_2$ with $\tr M_p(Z)>\tr|\operatorname{Re}Z|+\tr|\operatorname{Im}Z|$
is given; since $\operatorname{Re}Z$ and $i\operatorname{Im}Z$ are normal,
this is a violation of the triangle inequality for $F_{p,1}$.

The results of Section~\ref{sec:Qn} use part~(1) for $1\leq p<2$, so we
include a short proof of this case. The pair below differs from those
used in \cite{A1,Eriksson}, where the violation is derived from a Taylor
expansion, without an explicit range of the parameter. Up to an orthogonal
similarity, however, it lies in the same three-dimensional real subspace
of $\mathbb M_2(\mathbb R)$ considered there. What we add is an explicit
range of the parameter and a direct proof by elementary estimates.

\begin{proposition}\label{prop:Utn}
Let $1\le p<2$, $U=\frac1{\sqrt2}\begin{pmatrix}1&-1\\1&1\end{pmatrix}$
and $N=\begin{pmatrix}0&0\\1&0\end{pmatrix}$. If
$0<t<2\bigl(2^{1/p-1/2}-1\bigr)$, then
\[
 F_{p,\infty}(U+tN)>1+2^{-1/p}t=F_{p,\infty}(U)+F_{p,\infty}(tN).
\]
\end{proposition}

\begin{proof}
The equality holds because $U$ is unitary and $|N|^p+|N^*|^p=I_2$. For
a unit vector $v$, Jensen's inequality for the spectral measures of $|X|$
and $|X^*|$, together with convexity of $x\mapsto x^p$, gives
\[
 \langle M_p(X)^pv,v\rangle\ge\langle M_1(X)v,v\rangle^p,
\]
hence $F_{p,\infty}\ge F_{1,\infty}$. Put $a=2^{-1/2}$ and $Z=U+tN$, so
that $\det Z=1+at>0$. Every positive definite $H\in\mathbb M_2$ satisfies
\begin{equation}\label{eq:sqrt2}
 H^{1/2}=\frac{H+\sqrt{\det H}\,I_2}{\sqrt{\tr H+2\sqrt{\det H}}},
\end{equation}
by the Cayley--Hamilton theorem applied to $H^{1/2}$. Using this formula
for $H=Z^*Z$ and $H=ZZ^*$ we obtain
\[
 F_{1,\infty}(Z)=\frac{2+3at+t^2/2}{\sqrt{4+4at+t^2}}
 \ge\frac{2+3at+t^2/2}{2+at+t^2/4}
 \ge1+\frac{\sqrt2\,t}{2+t},
\]
by concavity of the square root and since $t<2(\sqrt2-1)<1$. Finally,
$\sqrt2/(2+t)>2^{-1/p}$ is equivalent to the assumed bound on $t$.
\end{proof}

\begin{remark}\label{rem:finite}
For $1\leq p<\infty$ with $p\ne2$, the operator-norm failure
also extends to every sufficiently large finite Schatten exponent $q$. Indeed,
$F_{p,q}(X)\to F_{p,\infty}(X)$ as $q\to\infty$.
For a fixed witness pair from Theorem~\ref{thm:ext}(1), the triangle
defect therefore converges to a strictly positive number and remains
positive for all sufficiently large $q$. Choosing $1<q<\infty$ also
shows that the failure occurs for strictly convex outer norms, since
the Schatten norms in this range are uniformly convex \cite{McC}.
\end{remark}

The preceding results disprove the norm property when it is required to hold for every symmetric outer norm. They leave a different question: for a fixed modulus exponent $p$, which Schatten outer norms still yield a norm?

For this reason, we introduce, for $n\geq2$ and $1\leq p<\infty$, the set
\[
 Q_n(p)=\bigl\{q\in[1,\infty]:\ F_{p,q}(X+Y)\leq F_{p,q}(X)+F_{p,q}(Y)
 \text{ for all }X,Y\in\Mn\bigr\}.
\]

\begin{proposition}\label{prop:Qn}
	For every $n\geq2$ and $1\leq p<\infty$, the set $Q_n(p)$ is
	closed in $[1,\infty]$, contains $p$, and satisfies
	$Q_{n+1}(p)\subseteq Q_n(p)$. Furthermore,
	$Q_n(2)=[1,\infty]$ for every $n\geq2$, whereas for each
	$p\ne2$ there exists a finite constant $q_0(p)$, independent
	of $n$, such that
	\[
	Q_n(p)\subseteq
	\begin{cases}
		[1,q_0(p)], & 1\leq p<2,\\[2pt]
		[p/2,q_0(p)], & p>2.
	\end{cases}
	\]
\end{proposition}

\begin{proof}
Since $\Mp(X)^p=(|X|^p+|X^*|^p)/2$ and $\tr|X^*|^p=\tr|X|^p$, we
have
\[
 F_{p,p}(X)^p=\tr\Mp(X)^p=\|X\|_p^p,
\]
so $F_{p,p}=\|\cdot\|_p$ and $p\in Q_n(p)$. For a fixed $Z\in\Mn$, the
function $q\mapsto F_{p,q}(Z)$ is the $\ell^q$-norm of the vector of
eigenvalues of $M_p(Z)$, and is therefore continuous on $[1,\infty]$.
Hence, for fixed $X,Y$, the set of all $q$ satisfying the triangle
inequality at $(X,Y)$ is closed, and $Q_n(p)$ is the intersection of
these sets. If $q\in Q_{n+1}(p)$ and $X,Y\in\Mn$, then the triangle
inequality for $X\oplus0_1$ and $Y\oplus0_1$ and \eqref{eq:directsum} give
it for $X$ and $Y$, so $q\in Q_n(p)$. Iterating,
$Q_n(p)\subseteq Q_2(p)$.

The case $p=2$ is Zhang's theorem \cite{Z}. For $p\ne2$,
Theorem~\ref{thm:ext}(1) establishes that $\infty\notin Q_2(p)$. Since
$Q_2(p)$ is closed in $[1,\infty]$, it is contained in $[1,q_0]$
for some $q_0<\infty$. For $p>2$, Theorem~\ref{thm:ext}(2) shows that
no $q\in[1,p/2)$ belongs to $Q_2(p)$.
\end{proof}

The set of Schatten exponents that are admissible in every dimension is
\[
 Q(p)=\bigcap_{n\geq2}Q_n(p).
\]
By Proposition~\ref{prop:Qn}, $Q(p)$ is a closed set containing $p$, and
for $p\ne2$ it is a proper subset of $[1,\infty]$.

\section{A first-variation obstruction for the arithmetic symmetric modulus}\label{sec:gradient}

To establish the failure of the Ky Fan norms and of the remaining Schatten norms for $M_1$, we will construct a pair of invertible matrices at which the triangle equality holds, but the gradients required by that equality are different. The following elementary necessary condition for a differentiable norm supplies the obstruction. We regard $\Mn$ as a
real vector space with inner product
\[
 \langle Z,V\rangle=\operatorname{Re}\tr(Z^*V).
\]
If a function $F\colon\Mn\to\mathbb R$ is differentiable at $X$, its
gradient $\nabla F(X)$ is the unique matrix in $\Mn$ such that
\[
 dF(X)[V]=\langle\nabla F(X),V\rangle\qquad(V\in\Mn).
\]
Some of the functionals considered below, such as those defined by the
operator norm and the other Ky Fan norms, are not differentiable
everywhere. We use the notation $\nabla F(X)$ only at points where
differentiability has been established.

Throughout this section, a symmetric norm $N$ on $\Mn$ is written
as $N(Z)=g(s(Z))$, where $s_1(Z)\geq\dots\geq s_n(Z)$ are the singular
values of $Z$, $s(Z)=(s_1(Z),\dots,s_n(Z))$, and $g$ is a symmetric
gauge function on $\mathbb R^n$, that is, a norm invariant under
permutations and sign changes of the coordinates
\cite[Chapter~IV]{Bh}. We write $N=g\circ s$.

\begin{lemma}\label{lem:equality}
Let $F$ be a norm on $\Mn$ and let $X_0,Y_0\in\Mn$ be such that $F$ is
differentiable at $X_0$, $Y_0$ and $X_0+Y_0$. If
\[
 F(X_0+Y_0)=F(X_0)+F(Y_0),
\]
then
\[
 \nabla F(X_0)=\nabla F(Y_0)=\nabla F(X_0+Y_0).
\]
\end{lemma}
\begin{proof}
The function $X\mapsto F(X+Y_0)-F(X)-F(Y_0)$ is nonpositive by the
triangle inequality and vanishes at $X_0$ by hypothesis. Hence it attains a maximum at
$X_0$, and its gradient $\nabla F(X_0+Y_0)-\nabla F(X_0)$ vanishes there.
Exchanging the roles of $X_0$ and $Y_0$ gives the other equality.
\end{proof}

We next compute the gradients of $X\mapsto N(M_1(X))$ at
invertible matrices whose arithmetic symmetric modulus has simple
spectrum.

\begin{lemma}\label{lem:gradient}
Let $N=g\circ s$ be a symmetric norm on $\Mn$ and let
$F(Z)=N(M_1(Z))$ for $Z\in\Mn$. Let $X\in\Mn$ be an invertible matrix such
that $M_1(X)$ has $n$ distinct eigenvalues $\mu_1>\dots>\mu_n$, with
corresponding spectral projections $P_1,\dots,P_n$, and suppose that $g$ is
differentiable at $\mu=(\mu_1,\dots,\mu_n)$. Define the Hermitian matrix
\[
 \Phi=\sum_{i=1}^n\partial_ig(\mu)\,P_i,
\]
and let $G_1,G_2\in\Mn$ be the unique solutions of the Sylvester equations
\begin{equation}\label{eq:sylvester}
 |X|G_1+G_1|X|=\Phi,\qquad |X^*|G_2+G_2|X^*|=\Phi.
\end{equation}
Then $F$ is differentiable at $X$, and
\begin{equation}\label{eq:grad}
 \nabla F(X)=XG_1+G_2X.
\end{equation}
Moreover, if $X=WR$ with $W$ unitary and $R$ positive definite, and if
$G_1,G_2$ are the solutions of \eqref{eq:sylvester} with $\Phi$ replaced by
the identity matrix $I_n$, then $XG_1+G_2X=W$.
\end{lemma}

\begin{proof}
We first recall that matrix functions are differentiable. Let $f$ be a
$C^1$ function on an open interval. Then the map $H\mapsto f(H)$ is
differentiable on the set of Hermitian matrices with spectrum in that
interval. This is the Daleckii--Krein formula
\cite[Theorem~V.3.3]{Bh}, stated there for the interval $(-1,1)$; its
proof applies verbatim to any open interval. We apply it to
$f(x)=x^{1/2}$ on $(0,\infty)$. Since $X$ is invertible, $X^*X$ and $XX^*$
are positive definite, so $|X|=(X^*X)^{1/2}$ and $|X^*|=(XX^*)^{1/2}$ are
differentiable functions of $X$ on the open set of invertible matrices.
Hence so is $M=M_1(X)$, which is positive definite there.

By continuity of eigenvalues, every Hermitian matrix $M'$ near $M$
is positive definite and has $n$ distinct eigenvalues
$\mu_1(M')>\dots>\mu_n(M')$. These are real-analytic functions of $M'$,
since the corresponding spectral projections are given by Riesz
integrals over fixed contours, and $d\mu_i=\tr(P_i\,dM)$ at $M$. As
$s(M')=(\mu_1(M'),\dots,\mu_n(M'))$ for such $M'$, the chain rule shows
that $N$ is differentiable at $M$, with
$dN=\sum_i\partial_ig(\mu)\,d\mu_i=\tr(\Phi\,dM)$. Hence $F$ is
differentiable at $X$, and $dF=\tr(\Phi\,dM)$, where
$dM=(d|X|+d|X^*|)/2$.
Differentiating $|X|^2=X^*X$ gives
$\tr(\Phi\,d|X|)=\tr\bigl(G_1\,d(X^*X)\bigr)=2\langle XG_1,dX\rangle$,
and similarly $\tr(\Phi\,d|X^*|)=2\langle G_2X,dX\rangle$. This proves
\eqref{eq:grad}. If $X=WR$ with $W$ unitary and
$R$ positive definite, then $|X|=R$ and $|X^*|=WRW^*$; for $\Phi=I_n$
one gets $G_1=\tfrac12R^{-1}$ and $G_2=\tfrac12WR^{-1}W^*$, so
$XG_1+G_2X=W$.
\end{proof}

The construction exploits the fact that, for a fixed unitary $W$, the map $R\mapsto M_1(WR)=(R+WRW^*)/2$ is linear on positive definite matrices. This allows us to impose an exact triangle equality before comparing the gradients.
Let $E_{jk}$ denote the matrix units and put
\[
 W=\begin{pmatrix}0&-1&0\\1&0&0\\0&0&1\end{pmatrix},\qquad
 P_0=I_3+\tfrac12(E_{13}+E_{31}),\qquad E=E_{12}+E_{21},
\]
\[
 X_0=W\bigl(P_0+\tfrac14E\bigr),\qquad Y_0=W\bigl(P_0-\tfrac14E\bigr).
\]
Then $X_0+Y_0=W(2P_0)$. We compare the gradients at $X_0+Y_0$ and at $X_0$,
which are invertible by the next lemma. For a Hermitian
$\Phi\in\mathbb M_3$, let $\mathcal D(\Phi)$ denote the difference between
the values of $XG_1+G_2X$ for $X=X_0+Y_0$ and for $X=X_0$, where $G_1,G_2$
solve \eqref{eq:sylvester} with this $\Phi$.

\begin{lemma}\label{lem:config}
The matrices $X_0$ and $Y_0$ defined above and their sum $X_0+Y_0$ are
real and invertible, and
\[
 M_1(X_0)=M_1(Y_0)=L:=I_3+\tfrac12\Gamma,
 \qquad M_1(X_0+Y_0)=2L,
 \qquad
 \Gamma=\tfrac12(E_{13}+E_{31}+E_{23}+E_{32}).
\]
The eigenvalues of $L$ are $\lambda_+=1+\sqrt2/4$, $1$ and
$\lambda_-=1-\sqrt2/4$, with spectral projections
\[
 P_+=\Gamma^2+\tfrac1{\sqrt2}\Gamma,\qquad
 P_\circ=I_3-2\Gamma^2,\qquad
 P_-=\Gamma^2-\tfrac1{\sqrt2}\Gamma.
\]
The map $\mathcal D$ is linear and, for all real $\alpha,\beta,\gamma$,
\begin{equation}\label{eq:Dabc}
 \mathcal D(\alpha P_++\beta P_\circ+\gamma P_-)
 =\Bigl((\alpha+\gamma-2\beta)+\tfrac7{\sqrt2}(\alpha-\gamma)\Bigr)
 \frac{K}{3540},
 \qquad
 K=\begin{pmatrix}1&0&-4\\0&1&-30\\30&-4&0\end{pmatrix}.
\end{equation}
\end{lemma}

\begin{proof}
These are real matrices. The matrices $P_0\pm\frac14E$ have eigenvalues
$1$ and $1\pm\sqrt5/4$, so they are positive definite, and $WEW^*=-E$.
In particular, $X_0$, $Y_0$ and $X_0+Y_0=W(2P_0)$ are invertible,
$|X_0|=P_0+\frac14E$ and $|X_0^*|=W(P_0+\frac14E)W^*$, and similarly for
$Y_0$.
Consequently
\[
 M_1(X_0)=M_1(Y_0)=\frac{P_0+WP_0W^*}{2}=I_3+\tfrac12\Gamma=L,
 \qquad M_1(X_0+Y_0)=2L.
\]
The relation $WEW^*=-E$ is the reason for choosing opposite perturbations of $P_0$: their contributions disappear from the symmetric moduli. The matrices themselves remain different, and this difference will be detected by the gradient computation below.
The eigenvalues of $\Gamma$ are $\pm1/\sqrt2$ and $0$, so those of $L$ are
$\lambda_\pm=1\pm\sqrt2/4$ and $1$, with spectral projections
$\Gamma^2\pm \Gamma/\sqrt2$ and $I_3-2\Gamma^2$.

The matrix $\Phi$ enters the expression $XG_1+G_2X$ through $G_1$ and
$G_2$, which solve the linear equations \eqref{eq:sylvester} with right-hand
side $\Phi$. They depend linearly on $\Phi$, and hence so does
$\mathcal D(\Phi)$. Since $X_0=W(P_0+\frac14E)$ and $X_0+Y_0=W(2P_0)$
have the same unitary factor $W$, the last part of
Lemma~\ref{lem:gradient} gives $\mathcal D(I_3)=0$. A direct
computation, which amounts to solving Sylvester equations with
rational coefficients, gives
$\mathcal D(\Gamma)=7\,\mathcal D(\Gamma^2)$ and
$\mathcal D(\Gamma^2)=K/3540$. Hence
$\mathcal D(P_\pm)=(1\pm7/\sqrt2)\,\mathcal D(\Gamma^2)$ and
$\mathcal D(P_\circ)=-2\,\mathcal D(\Gamma^2)$, and \eqref{eq:Dabc}
follows by linearity.
\end{proof}

In the notation introduced at the beginning of this section, for
$1\leq k\leq n$ the \emph{Ky Fan $k$-norm} is
$\|X\|_{(k)}=\sum_{i=1}^ks_i(X)$; its gauge function is the sum of the
$k$ largest absolute values of the coordinates. Thus $\|\cdot\|_{(1)}$
is the operator norm and $\|\cdot\|_{(n)}$ is the trace norm.

The following theorem characterizes the Ky Fan norms that are admissible
for the arithmetic modulus. For $n\geq3$ it follows from the
configuration of Lemma~\ref{lem:config} after adjoining a positive
diagonal block; for $n=2$ it reduces to the operator norm.

\begin{theorem}\label{thm:kyfan}
Let $n\geq2$ and $1\leq k\leq n$. The functional
$X\mapsto\|M_1(X)\|_{(k)}$ is a norm on $\Mn$ if and only if $k=n$.
Moreover, for every $k<n$ there exist $A,B\in\mathbb M_n(\mathbb R)$ such
that
\[
 \|M_1(A+B)\|_{(k)}>\|M_1(A)\|_{(k)}+\|M_1(B)\|_{(k)}.
\]
\end{theorem}

\begin{proof}
For $k=n$ we have
\[
 \|M_1(X)\|_{(n)}=\tr M_1(X)=\frac{\tr|X|+\tr|X^*|}2=\|X\|_1.
\]
For $n=2$, the only remaining case is $k=1$, the operator norm, and the
real pair of Proposition~\ref{prop:Utn} with $p=1$ violates the triangle
inequality; see also \cite{Z}. Assume therefore that $n\geq3$ and
$1\leq k\leq n-1$, and put $F(X)=\|M_1(X)\|_{(k)}$.

We first record a differentiability property. Let $M$ be positive
definite with eigenvalues $\lambda_1\geq\dots\geq\lambda_n$ satisfying
$\lambda_k>\lambda_{k+1}$, and let $P(M')$ denote the spectral
projection of a Hermitian matrix $M'$ for its $k$ largest eigenvalues.
By continuity of eigenvalues, the gap persists for $M'$ near $M$. If
$\mathcal C$ is a fixed circle that encloses
$\lambda_1,\dots,\lambda_k$ and leaves $\lambda_{k+1},\dots,\lambda_n$
outside, then, for $M'$ near $M$,
\[
 P(M')=\frac1{2\pi i}\oint_{\mathcal C}(zI_n-M')^{-1}\,dz,
\]
so $P(M')$ is a real-analytic function of $M'$. If $M'$ is positive definite,
$\|M'\|_{(k)}$ is the sum of its $k$ largest eigenvalues, that is,
$\|M'\|_{(k)}=\tr\bigl(P(M')M'\bigr)$. Therefore differentiation at $M$ with $P=P(M)$ gives
$d\|M\|_{(k)}=\tr(P\,dM)+\tr(dP\,M)$. Differentiating $P^2=P$ yields
$P\,dP\,P=0$ and $(I_n-P)\,dP\,(I_n-P)=0$. As $M$ commutes with $P$,
\[
 \tr(dP\,M)=\tr(P\,dP\,P\,M)+\tr\bigl((I_n-P)\,dP\,(I_n-P)\,M\bigr)=0,
\]
so $d\|M\|_{(k)}=\tr(P\,dM)$. The derivation of \eqref{eq:grad} in the
proof of Lemma~\ref{lem:gradient} used only that $dF=\tr(\Phi\,dM)$ with
$\Phi$ Hermitian. Hence $F$ is differentiable at every invertible $X$
for which $M_1(X)$ has $\lambda_k>\lambda_{k+1}$, and \eqref{eq:grad}
holds with $\Phi$ equal to the spectral projection of $M_1(X)$ for its
$k$ largest eigenvalues.

Now let $W$, $P_0$, $E$, $X_0$, $Y_0$, $L$, $P_\pm$ and $P_\circ$ be as in
Lemma~\ref{lem:config}, and write $R_1=P_0+\frac14E$; recall that the
eigenvalues of $L$ are $\lambda_+=1+\sqrt2/4>1>\lambda_-=1-\sqrt2/4$. Put
$j=\min\{k,2\}$, $a=k-j$ and $b=n-3-a$. Then $j\in\{1,2\}$ and
$a,b\geq0$. Let $C=2I_a\oplus\frac12I_b$, omitting empty blocks, and
define the real invertible matrices
\[
 X=X_0\oplus C,\qquad Y=Y_0\oplus C,\qquad X+Y=(X_0+Y_0)\oplus2C.
\]
Since $C$ is positive, $M_1(C)=C$, and hence, by Lemma~\ref{lem:config},
\[
 M_1(X)=M_1(Y)=L\oplus C,\qquad M_1(X+Y)=2(L\oplus C).
\]
In particular, $F(X+Y)=F(X)+F(Y)$. The eigenvalues of $L\oplus C$ are
$\lambda_+$, $1$, $\lambda_-$, together with $2$ (with multiplicity $a$)
and $\frac12$ (with multiplicity $b$). Since $2>\lambda_+$ and
$\frac12<\lambda_-$, the $k$th and $(k+1)$th largest eigenvalues of
$L\oplus C$ are the $j$th and $(j+1)$th largest eigenvalues of $L$, which
are distinct. The same holds for $2(L\oplus C)$. Therefore $F$ is
differentiable at $X$, $Y$ and $X+Y$. At all three matrices, the
corresponding spectral projection is
\[
 \Phi=\Pi_j\oplus I_a\oplus0_b,\qquad
 \Pi_1=P_+,\quad \Pi_2=P_++P_\circ=I_3-P_-.
\]

The matrices $|X|=R_1\oplus C$ and $|X^*|=WR_1W^*\oplus C$, as well as
$\Phi$, are block diagonal. By uniqueness of the solutions of the
Sylvester equations, $G_1$ and $G_2$ in \eqref{eq:grad} are block
diagonal, and the same holds for $X+Y$. In a scalar block $cI_m$ with
$\Phi$-block $\phi I_m$, where $\phi\in\mathbb R$, one gets
$G_1=G_2=\frac{\phi}{2c}I_m$; the gradient block is then $\phi I_m$,
which is independent of $c$. In the $3\times3$ block, the two gradients
are those compared in Lemma~\ref{lem:config}, with $\Phi=\Pi_j$. Hence
\[
 \nabla F(X+Y)-\nabla F(X)=\mathcal D(\Pi_j)\oplus0_{n-3}.
\]
By \eqref{eq:Dabc},
\[
 \mathcal D(P_+)=\Bigl(1+\tfrac7{\sqrt2}\Bigr)\frac{K}{3540},
 \qquad
 \mathcal D(I_3-P_-)=\mathcal D(P_++P_\circ)
 =\Bigl(\tfrac7{\sqrt2}-1\Bigr)\frac{K}{3540},
\]
and both are nonzero. By Lemma~\ref{lem:equality}, $F$ is not a norm on
$\Mn$. 

It remains to exhibit a real pair that violates the triangle inequality.
Consider the function
\[
 h(Z)=F(Z+Y)-F(Z)-F(Y),
\]
which is positive at $Z$ exactly when the pair $(Z,Y)$ violates it. We know
that $h(X)=0$. Since $F$ is differentiable at $X$ and at $X+Y$, the function
$h$ is differentiable at $X$, and
\[
 \nabla h(X)=\nabla F(X+Y)-\nabla F(X)=\lambda\,(K\oplus0_{n-3}),
 \qquad\lambda>0.
\]
Hence the derivative of $\varepsilon\mapsto h\bigl(X+\varepsilon(K\oplus0_{n-3})\bigr)$ at
$\varepsilon=0$ is $\lambda\|K\|_2^2>0$, and so
$h\bigl(X+\varepsilon(K\oplus0_{n-3})\bigr)>0$ for all sufficiently small
$\varepsilon>0$. For such $\varepsilon$, the matrices $A=X+\varepsilon(K\oplus0_{n-3})$ and $B=Y$ are real and have
the required property.
\end{proof}

\begin{corollary}\label{cor:p1}
	For every $n\geq3$ and
	$1<q\leq\infty$, there exist $A,B\in\mathbb M_n(\mathbb R)$
	such that
	\[
	F_{1,q}(A+B)>F_{1,q}(A)+F_{1,q}(B).
	\]
	Consequently, $Q_n(1)=\{1\}$ for every $n\geq3$, and
	$Q(1)=\{1\}$.
\end{corollary}

\begin{proof}
Recall that $1\in Q_n(1)$, since $F_{1,1}(X)=\tr M_1(X)=\|X\|_1$. Fix
$1<q\leq\infty$ and put $F=F_{1,q}$.

\emph{Choice of the matrices.} Put $c_i=\lambda_-/(i+1)$ for
$1\leq i\leq n-3$; these numbers are distinct and lie in $(0,\lambda_-)$.
Let
\[
 C=\diag(c_1,\dots,c_{n-3}),\qquad
 v=(\lambda_+,1,\lambda_-,c_1,\dots,c_{n-3}),\qquad
 X=X_0\oplus C,\qquad Y=Y_0\oplus C.
\]
Exactly as in the proof of Theorem~\ref{thm:kyfan},
$M_1(X)=M_1(Y)=L\oplus C$, $M_1(X+Y)=2(L\oplus C)$ and
$F(X+Y)=F(X)+F(Y)$.

\emph{Differentiability of $F$.} The gauge $g(x)=\|x\|_q$ of the Schatten
$q$-norm is differentiable at $v$ and at $2v$. For $1<q<\infty$ one has
$\partial_ig(v)=v_i^{q-1}/\|v\|_q^{q-1}$, so the first three partial
derivatives are
\[
 (\alpha,\beta,\gamma)
 =\frac{(\lambda_+^{q-1},1,\lambda_-^{q-1})}{\|v\|_q^{q-1}}.
\]
For $q=\infty$, $g(x)=\max_i|x_i|$ is differentiable at $v$ because
$\lambda_+$ is its unique largest coordinate, and
$(\alpha,\beta,\gamma)=(1,0,0)$. Since $\lambda_+>1>\lambda_-$ and $q>1$, in
both cases $\alpha\geq\beta\geq\gamma$ and $\alpha>\gamma$.

The matrices $X$, $Y$ and $X+Y$ are invertible, and the eigenvalues of their
arithmetic moduli, which are the coordinates of $v$ or of $2v$, are
distinct. Hence, by Lemma~\ref{lem:gradient}, $F$ is differentiable at
these three matrices. Moreover, $\nabla g(2v)=\nabla g(v)$ by homogeneity,
and $L\oplus C$ and $2(L\oplus C)$ have the same spectral projections.
Therefore \eqref{eq:grad} holds at the three matrices with the same
\[
 \Phi=(\alpha P_++\beta P_\circ+\gamma P_-)
 \oplus\diag(\delta_1,\dots,\delta_{n-3}),\qquad
 \delta_i=\partial_{3+i}g(v).
\]

\emph{Comparison of the gradients.} The block-diagonal argument in the
proof of Theorem~\ref{thm:kyfan} holds for arbitrary real entries of
$\Phi$. Together with \eqref{eq:Dabc}, it gives
\[
 \nabla F(X+Y)-\nabla F(X)
 =\Bigl((\alpha+\gamma-2\beta)+\tfrac7{\sqrt2}(\alpha-\gamma)\Bigr)
 \frac{K\oplus0_{n-3}}{3540}.
\]
Since $\alpha\geq\beta$, we have
$\alpha+\gamma-2\beta\geq-(\alpha-\gamma)$, so the coefficient in
parentheses is at least $(7/\sqrt2-1)(\alpha-\gamma)>0$. Hence
$\nabla F(X+Y)\neq\nabla F(X)$. By Lemma~\ref{lem:equality}, $F_{1,q}$ is
not a norm on $\Mn$, and, as in the proof of Theorem~\ref{thm:kyfan}, the
real pair $X+\varepsilon(K\oplus0_{n-3})$, $Y$ violates the triangle
inequality for all sufficiently small $\varepsilon>0$.

Thus $q\notin Q_n(1)$ for every $1<q\leq\infty$. With $1\in Q_n(1)$ this
gives $Q_n(1)=\{1\}$ for every $n\geq3$, and hence $Q(1)=\{1\}$.
\end{proof}

\begin{remark}\label{rem:kyfan-p}
The direction $K$ in \eqref{eq:Dabc} does not depend on the outer norm. For
$n=3$, the pair $X_0+\varepsilon K$, $Y_0$ therefore violates the triangle inequality
for all the norms excluded in Theorem~\ref{thm:kyfan} and
Corollary~\ref{cor:p1}, provided that $\varepsilon>0$ is small enough, depending on the
norm. The argument is specific to $p=1$, since it uses that
$R\mapsto M_1(WR)$ is linear. For other values of $p$ we only note the
following. If $p>2$, no Ky Fan norm is admissible on $\Mn$, $n\geq2$. For
$k=1$ this is Theorem~\ref{thm:ext}(1). For $k\geq2$, adjoin a zero block to
a pair in $\mathbb M_2$ that violates the triangle inequality for the trace
norm (Theorem~\ref{thm:ext}(2)); all the symmetric moduli involved have rank
at most two, so their Ky Fan $k$-norms and trace norms coincide. If $1<p<2$,
we do not know whether the trace norm is admissible; see
Problem~\ref{prob:Qn}(c).
\end{remark}

Corollary~\ref{cor:p1} also has a consequence for optimal constants. For
$m\geq2$, $n\geq1$ and $1\leq q\leq\infty$, let $c_q^{\rm sym}(m,n)$
be the smallest constant $c$ such that
\[
\Bigl\|M_1\Bigl(\sum_{k=1}^mA_k\Bigr)\Bigr\|_q
\leq c\,\Bigl\|\sum_{k=1}^mM_1(A_k)\Bigr\|_q
\qquad\text{for all }A_1,\dots,A_m\in\Mn.
\]
The problem of determining these constants was posed by Zhang \cite{ZS}; see
also \cite[Problem~7.14]{BZ}. He proved
\cite[Theorem~8.1 in the preprint version]{ZS} that
$c_1^{\rm sym}(m,n)=1$ and that, for $n\geq3$,
\[
 c_\infty^{\rm sym}(m,n)=\sqrt2,\qquad
 c_q^{\rm sym}(m,n)\geq\Bigl(\frac{2^{q/2}+2^{1-q/2}}3\Bigr)^{1/q}.
\]
This lower bound is larger than $1$ only for $q>2$. For $q=2$, a numerical
example in \cite[Example~8.2 in the preprint version]{ZS} gives
$c_2^{\rm sym}(m,n)>1$ for every $n\geq2$. The next corollary covers all the
exponents $q>1$ when $n\geq3$, and is new for $1<q<2$. The constants studied
in \cite[Theorem~2]{Eriksson} are different, since there the operator norm is
used and the right-hand side is $\sum_k\|M_p(A_k)\|_\infty$.

\begin{corollary}\label{cor:csym}
	For every $1<q\leq\infty$, $m\geq2$ and $n\geq3$, one has
	$c_q^{\rm sym}(m,n)>1$.
\end{corollary}

\begin{proof}
	By Corollary~\ref{cor:p1}, there are $X,Y\in\Mn$ with
	$F_{1,q}(X+Y)>F_{1,q}(X)+F_{1,q}(Y)$. By the triangle inequality for
	the Schatten $q$-norm,
	\[
	\|M_1(X+Y)\|_q>\|M_1(X)\|_q+\|M_1(Y)\|_q\geq\|M_1(X)+M_1(Y)\|_q.
	\]
	Taking $A_1=X$, $A_2=Y$ and $A_k=0$ for $3\leq k\leq m$ gives the
	claim.
\end{proof}

The violations in Corollary~\ref{cor:p1} come from a first-order
perturbation of an equality case. For this reason,
Corollary~\ref{cor:csym} does not provide an explicit lower bound for
$c_q^{\rm sym}(m,n)$.

\section{Structure of the admissible exponent sets}\label{sec:Qn}

In this section we study the structure of the sets $Q_n(p)$. The main
results are the following:
\begin{enumerate}
\item[(i)] the set $Q_2(p)$ is an interval for every $p\geq1$
(Proposition~\ref{prop:interval});
\item[(ii)] the exact description of $Q_2(1)$ (Theorem~\ref{thm:Q21});
\item[(iii)] the form of $Q_2(p)$ for $1<p<2$ (Theorem~\ref{thm:Q2});
\item[(iv)] the behavior of $Q_n(p)$ as $p\downarrow1$
(Proposition~\ref{prop:near1});
\item[(v)] the form of $Q_n(p)$ for $1<p<2$ and arbitrary $n$
(Theorem~\ref{thm:Qn-finite}).
\end{enumerate}

We write
\[
 B_p(X)=M_p(X)^p=\frac{|X|^p+|X^*|^p}{2},
\]
so that $F_{p,q}(X)=\bigl(\tr B_p(X)^{q/p}\bigr)^{1/q}$ for finite $q$.
Derivatives of functions on $\Mn$ are always taken over the underlying
real vector space, and $GL_2(\mathbb C)$ denotes the set of invertible
matrices in $\mathbb M_2$.

We begin by reformulating the norm property as a convexity property.
The functional $F_{p,q}$ is continuous and absolutely homogeneous, and
$F_{p,q}(X)=0$ only for $X=0$. For such a functional, being a norm is
equivalent to being convex. Indeed, the triangle inequality and
homogeneity imply convexity, while convexity and homogeneity give
\[
 F_{p,q}(X+Y)=2F_{p,q}\Bigl(\frac{X+Y}2\Bigr)\leq F_{p,q}(X)+F_{p,q}(Y).
\]
For finite $q$, this is also equivalent to the convexity of
$F_{p,q}^q=\tr B_p^{q/p}$: if $F_{p,q}$ is convex, so is its $q$-th power,
and if $F_{p,q}^q$ is convex, then the unit ball $\{F_{p,q}\leq1\}$ is
convex, which for a homogeneous functional gives the triangle inequality.

Convexity will be checked through second derivatives. Since $F_{p,q}$
need not be differentiable at singular matrices, we first show that it is
enough to consider invertible ones.

\begin{lemma}\label{lem:lines}
Let $f\colon\mathbb M_2\to\mathbb R$ be continuous on $\mathbb M_2$ and
twice continuously differentiable on $GL_2(\mathbb C)$. If
$D^2f(X)[H,H]\ge0$ for every $X\in GL_2(\mathbb C)$ and every
$H\in\mathbb M_2$, then $f$ is convex on $\mathbb M_2$.
\end{lemma}

\begin{proof}
Let $X,H\in\mathbb M_2$ and suppose first that $H$ is invertible. The
polynomial $z\mapsto\det(X+zH)$ has degree two and finitely many roots.
Choose real $\varepsilon_k\to0$ avoiding the imaginary parts of these
roots. Then $X+(t+i\varepsilon_k)H$ is invertible for all real $t$, so
the function $t\mapsto f(X+(t+i\varepsilon_k)H)$ has nonnegative second
derivative everywhere and is convex. Its pointwise limit
$t\mapsto f(X+tH)$ is convex. For arbitrary $H$, approximate it by
invertible matrices and pass to the limit again. Thus $f$ is convex on
every real line.
\end{proof}

In dimension two, $M_p(X)$ has only two eigenvalues, and the dependence
of the second derivative on $q$ is governed by a single weight. This
gives the first main result.

\begin{proposition}\label{prop:interval}
Let $p\geq1$. If $1\leq q_0<q_1<\infty$ and $q_0,q_1\in Q_2(p)$, then
$[q_0,q_1]\subseteq Q_2(p)$. In particular, $Q_2(p)$ is an interval.
\end{proposition}

\begin{proof}
Let $X\in GL_2(\mathbb C)$ be such that $M_p(X)$ has distinct
eigenvalues, and let $H\in\mathbb M_2$. Near $t=0$, write
$a(t)>b(t)>0$ for the eigenvalues of $M_p(X+tH)$, which are smooth
functions of $t$. For $q\geq1$ put
\[
 f_q(t)=F_{p,q}(X+tH)=(a(t)^q+b(t)^q)^{1/q},
 \qquad w=\frac{a(t)^q}{a(t)^q+b(t)^q}.
\]
Logarithmic differentiation gives
$(\log f_q)'=wa'/a+(1-w)b'/b$ and
$w'=qw(1-w)(a'/a-b'/b)$. Differentiating once more and adding
$((\log f_q)')^2$ yields
\begin{equation}\label{eq:weighted-hessian}
 \frac{f_q''}{f_q}
 =w\frac{a''}{a}+(1-w)\frac{b''}{b}
 +(q-1)w(1-w)\left(\frac{a'}a-\frac{b'}b\right)^2.
\end{equation}
Evaluate \eqref{eq:weighted-hessian} at $t=0$ and let $q$ vary.
The numbers $a,b,a',b',a'',b''$ do not depend on $q$. Put
$\ell=\log(a/b)>0$. Since $w/(1-w)=e^{\ell q}$, the weight $w(q)$
is strictly increasing in $q$ and satisfies $\frac12<w(q)<1$, and
$q=\ell^{-1}\log(w/(1-w))$. We may thus write the right-hand side
of \eqref{eq:weighted-hessian} as
\[
 \varphi(w)=w\frac{a''}{a}+(1-w)\frac{b''}{b}
 +\left(\frac{a'}a-\frac{b'}b\right)^2 h(w),
\]
where
\[
 h(w)=\left(\frac1\ell\log\frac{w}{1-w}-1\right)w(1-w).
\]
A direct differentiation gives
\[
 h'(w)=\ell^{-1}+(q-1)(1-2w),\qquad
 h''(w)=\frac{1-2w}{\ell w(1-w)}-2(q-1)<0
\]
on the range of $w(q)$ for $q\geq1$, because $w>\frac12$ there. Hence
$\varphi$ is concave.
Since $F_{p,q_0}$ and $F_{p,q_1}$ are convex, we have
$\varphi(w(q_0)),\varphi(w(q_1))\geq0$. For $q_0\leq q\leq q_1$,
concavity yields $\varphi(w(q))\geq0$, and therefore
\[
 D^2F_{p,q}(X)[H,H]=f_q''(0)=f_q(0)\varphi(w(q))\geq0.
\]

The function $F_{p,q}$ is smooth on $GL_2(\mathbb C)$, including
at matrices where the eigenvalues coincide. The set of matrices
where they coincide is the zero set of the real-analytic function
$(\tr B_p(X))^2-4\det B_p(X)$, which is nonzero at $\diag(1,2)$.
Since $GL_2(\mathbb C)$ is connected, the complement of this zero
set is dense. Continuity of the Hessian and Lemma~\ref{lem:lines}
now imply that $F_{p,q}$ is convex, so $q\in Q_2(p)$.
The last assertion follows from Proposition~\ref{prop:Qn}, since
$\infty\notin Q_2(p)$ for $p\neq2$ and $Q_2(2)=[1,\infty]$.
\end{proof}

\begin{remark}\label{rem:Q24}
For $p=4$, Theorem~\ref{thm:ext}(2) excludes every $q<2$, and
the integer counterexample at $(p,q)=(4,2)$ in
\cite[Proposition~1(b)]{Eriksson} excludes $q=2$. Hence
$Q_2(4)$ is a compact interval $[a,b]$ with $2<a\le4\le b<\infty$, and
$Q_n(4)\subseteq Q_2(4)\subset(2,\infty)$ for every $n\geq2$.
\end{remark}

For the nondegeneracy result below, it is more convenient to
differentiate the $q$-th power of $F_{p,q}$. The following
estimate is the counterpart of \eqref{eq:weighted-hessian} for
that power and again involves only a single spectral weight.

\begin{lemma}\label{lem:weighted-power}
Let $p\geq1$ and $q\geq p$ be finite, and set $r=q/p$.
Suppose that $X\in GL_2(\mathbb C)$, $H\in\mathbb M_2$, and that
$B_p(X)$ has distinct eigenvalues. Along the line $X+tH$, let
$\lambda(t)>\mu(t)>0$ be the eigenvalues of $B_p(X+tH)$ and put
\[
 G_q(t)=F_{p,q}(X+tH)^q=\lambda(t)^r+\mu(t)^r,
 \qquad \theta=\left(\frac{\mu}{\lambda}\right)^{r-1}.
\]
Then, with all derivatives evaluated at $t=0$,
\begin{equation}\label{eq:weighted-power}
 \frac{G_q''}{r\lambda^{r-1}}
 \geq\theta(\tr B_p)''+(1-\theta)\lambda''.
\end{equation}
Moreover, if $v$ is a unit eigenvector associated with
$\lambda(0)$, then $\lambda''(0)\geq\langle B_p''(X)v,v\rangle$,
where $B_p''(X)$ denotes the second derivative along the same line.
\end{lemma}

\begin{proof}
Differentiating twice gives
\[
 \frac{G_q''}{r}
 =\lambda^{r-1}\lambda''+\mu^{r-1}\mu''
 +(r-1)\bigl(\lambda^{r-2}(\lambda')^2
             +\mu^{r-2}(\mu')^2\bigr).
\]
Since $r\geq1$ and $\lambda''+\mu''=(\tr B_p)''$,
dividing by $\lambda^{r-1}$ yields \eqref{eq:weighted-power}.
For the last assertion, the smooth function
$\lambda(t)-\langle B_p(X+tH)v,v\rangle$ is nonnegative near
$t=0$ and vanishes at $t=0$, by the variational characterization
of the largest eigenvalue. Its second derivative there is
nonnegative.
\end{proof}

We now turn to the arithmetic modulus in dimension two. By
Proposition~\ref{prop:interval}, it suffices to find the right endpoint of
$Q_2(1)$, and we shall prove that it equals $4/3$. The argument rests on
two explicit formulas for the eigenvalues of $M_1(X)$. For $0\leq b\leq a$
and $q\geq1$, put
\[
 \Theta_q(a,b)=\bigl((a+b)^q+(a-b)^q\bigr)^{1/q}.
\]

\begin{lemma}\label{lem:closed}
Let $0\ne X\in\mathbb M_2$, and let $D_X$ be the
difference between the largest and the smallest eigenvalue of
$T_X=\frac12(X^*X+XX^*)$. The eigenvalues of $M_1(X)$ are
$\frac12(\|X\|_1\pm D_X/\|X\|_1)$, and hence
$F_{1,q}(X)=\frac12\Theta_q(\|X\|_1,D_X/\|X\|_1)$.
\end{lemma}

\begin{proof}
Let $s_1,s_2$ be the singular values of $X$. Formula \eqref{eq:sqrt2},
which extends to nonzero positive semidefinite matrices by continuity,
applied to $X^*X$ and $XX^*$ gives $M_1(X)=(T_X+|\det X|I_2)/\|X\|_1$,
because $s_1^2+s_2^2+2s_1s_2=\|X\|_1^2$. The eigenvalues of $T_X$ are
$\frac12(\|X\|_2^2\pm D_X)$, and
$\frac12\|X\|_2^2+|\det X|=\frac12\|X\|_1^2$.
\end{proof}

The second formula describes the same eigenvalues in real coordinates. Let
$\sigma_1,\sigma_2,\sigma_3$ be the Pauli matrices. The real span of
$I_2,i\sigma_1,i\sigma_2,i\sigma_3$ is the algebra $\mathbb H$ of
quaternions, and every $X\in\mathbb M_2$ can be written uniquely as
$X=X_1+iX_2$ with $X_1,X_2\in\mathbb H$. Let $x_1,x_2\in\mathbb R^4$ be the
coordinates of $X_1,X_2$ in this basis, and associate with $X$ the real
matrix $Z=[x_1\ x_2]\in\mathbb R^{4\times2}$. Put
\[
 e_0=(1,0,0,0)^T,\qquad J=\begin{pmatrix}0&1\\-1&0\end{pmatrix}.
\]

\begin{lemma}\label{lem:quat}
Let $\rho_1\geq\rho_2$ be the singular values of $Z$. The singular values
of $X$ are $\rho_1\pm\rho_2$, and if $X\neq0$, the eigenvalues of $M_1(X)$
are $\rho_1\pm|ZJZ^Te_0|/\rho_1$. Consequently,
\[
 F_{1,q}(X)=\Theta_q\bigl(\rho_1,|ZJZ^Te_0|/\rho_1\bigr).
\]
Moreover, $|ZJZ^Te_0|=c\,\rho_1\rho_2$, where $c\in[0,1]$ is the norm of
the orthogonal projection of $e_0$ onto the range of $Z$ when $Z$ has rank
two.
\end{lemma}

\begin{proof}
On $\mathbb H$, the determinant is the squared Euclidean norm of the
coordinates. Hence $\det X=|x_1|^2-|x_2|^2+2i\langle x_1,x_2\rangle$, so
$|\det X|$ is the difference $\rho_1^2-\rho_2^2$ of the eigenvalues of
$Z^TZ$. Also $\|X\|_2^2=2(|x_1|^2+|x_2|^2)=2(\rho_1^2+\rho_2^2)$. These two
identities determine the singular values $\rho_1\pm\rho_2$ of $X$, and in
particular $\|X\|_1=2\rho_1$.

Write $X=\alpha I_2+\sum_k\beta_k\sigma_k$ with $\alpha\in\mathbb C$ and
$\beta\in\mathbb C^3$. The products of Pauli matrices give
\[
 T_X=(|\alpha|^2+|\beta|^2)I_2
 +2\sum_k\operatorname{Re}(\bar\alpha\beta_k)\sigma_k,
\]
so $D_X=4|\operatorname{Re}(\bar\alpha\beta)|$. On the other hand,
$x_1=(\operatorname{Re}\alpha,\operatorname{Im}\beta)$ and
$x_2=(\operatorname{Im}\alpha,-\operatorname{Re}\beta)$, so
\[
 ZJZ^Te_0=(\operatorname{Im}\alpha)x_1-(\operatorname{Re}\alpha)x_2
 =(0,\operatorname{Re}(\bar\alpha\beta)).
\]
The formula for the eigenvalues now follows from Lemma~\ref{lem:closed}.
Finally, if $u_1,u_2$ are left singular vectors of $Z$, then
$ZJZ^T=\pm\rho_1\rho_2(u_1u_2^T-u_2u_1^T)$, which gives the last assertion.
\end{proof}

We first use Lemma~\ref{lem:closed} to exclude the exponents above $4/3$.
The idea is to perturb a segment, close to the nilpotent matrix $E_{12}$, on
which $F_{1,q}$ is affine for every $q$.

\begin{proposition}\label{prop:upper}
If $q>4/3$, then $F_{1,q}$ is not a norm on $\mathbb M_2$.
\end{proposition}

\begin{proof}
By Proposition~\ref{prop:Utn} with $p=1$, $F_{1,\infty}$ is not a norm, so
we may assume that $q<\infty$. For
$\varepsilon,\tau>0$ and $t\geq0$ let
\[
 Y(t)=\begin{pmatrix}0&1\\ (1+i\tau)t&\varepsilon\mu(t)\end{pmatrix},
 \qquad \mu(t)=1+t\bigl(1-\tfrac{i\tau}2\bigr),
\]
which is affine in $t$, and put $\omega=|1+i\tau|$. By
Lemma~\ref{lem:closed}, $F_{1,q}(Y(t))=S(t)\,\psi(r(t))$, where
$\psi(r)=\frac12\Theta_q(1,r)$ and
\[
 S(t)^2=(1+\omega t)^2+\varepsilon^2|\mu|^2,\qquad
 r(t)=\frac{\varepsilon}{S(t)^2}
 \sqrt{\bigl|\bar\mu+(1-i\tau)t\mu\bigr|^2+\varepsilon^2|\mu|^4}.
\]
These expressions define a smooth function $f=S\,\psi(r)$ in a
neighborhood of $t=0$, which coincides with $F_{1,q}\circ Y$ for small
$t\geq0$ only. If $F_{1,q}$ were convex, then $f$ would be convex on an
interval $[0,t_0)$, and this is enough to conclude that $f''(0)\geq0$. With
$d=1+\varepsilon^2$, a direct computation gives
\begin{align*}
 S(0)&=\sqrt d, & r(0)&=\frac{\varepsilon}{\sqrt d},\\
 S'(0)&=\frac{\omega+\varepsilon^2}{\sqrt d}, &
 r'(0)&=-\frac{2\varepsilon\tau^2}{(1+\omega)d^{3/2}},\\
 S''(0)&=\frac{\varepsilon^2\tau^2}{4d^{3/2}}
 \Bigl(5+\varepsilon^2-\frac8{1+\omega}\Bigr), &
 r''(0)&=\frac{\varepsilon\tau^2}{4d^{5/2}}
 \Bigl(\frac{32(\omega+\varepsilon^2)}{1+\omega}-11d\Bigr).
\end{align*}
Since $\psi'(r)/(r\psi(r))\to q-1$ and $\psi''(r)/\psi(r)\to q-1$ as
$r\to0$, substituting these values in
\[
 \frac{f''}{\psi(r)}=S''+(2S'r'+Sr'')\frac{\psi'(r)}{\psi(r)}
 +S\,(r')^2\frac{\psi''(r)}{\psi(r)}
\]
we obtain
\[
 \lim_{\varepsilon,\tau\to0}
 \frac{f''(0)}{\psi(r(0))\,\varepsilon^2\tau^2}
 =\frac14-2(q-1)+\frac54(q-1)=\frac{4-3q}4<0.
\]
Hence $f''(0)<0$ for small $\varepsilon,\tau$, and $F_{1,q}$ is not convex.
\end{proof}

It remains to prove that $F_{1,4/3}$ is convex. For this we use
Lemma~\ref{lem:quat}, whose symmetries reduce the Hessian to a family with
few parameters.

\begin{lemma}\label{lem:hessian}
Let $1<q<\infty$. For $0<y<1$ write $\xi=\partial_a\Theta_q$,
$\eta=\partial_b\Theta_q$ and $\zeta=\partial_b^2\Theta_q$ for the partial
derivatives at $(1,y)$. The functional $F_{1,q}$ is convex on $\mathbb M_2$
if and only if, for all $0<y<c\leq1$,
\begin{gather}
 \xi-\frac{\eta y(2-c^2)}{c^2}-\frac{\eta^2(1-c^2)}{\zeta c^2}\ge0,
 \label{eq:II}\\
 \Bigl(\xi+\frac{\eta y(1-c^2)}{c^2}-\eta^2(1-c^2)\kappa\Bigr)\beta
 -\gamma^2\ge0,\label{eq:III}
\end{gather}
where
\begin{gather*}
 \kappa=\frac{\xi-\eta y}{\xi^2-\eta^2c^2},\qquad
 \beta=\frac\eta y-\eta^2(1-c^2)\kappa,\\
 \gamma=-\frac{\eta(2-c^2)}c
 +\eta^2(1-c^2)\,\frac{\xi y/c-\eta c}{\xi^2-\eta^2c^2}.
\end{gather*}
\end{lemma}

\begin{proof}
By Lemma~\ref{lem:lines}, convexity is equivalent to the positive
semidefiniteness of the Hessian of $F_{1,q}$ at every invertible $X$, that
is, at every $Z$ with $\rho_1>\rho_2$. For a unit vector
$e\in\mathbb R^4$ let
\[
 G_e(Z)=\Theta_q\bigl(\rho_1(Z),|ZJZ^Te|/\rho_1(Z)\bigr),
\]
so that $F_{1,q}(X)=G_{e_0}(Z)$. If $U$ and $V$ are real orthogonal
matrices of sizes $4$ and $2$, then $VJV^T=\pm J$ and
$G_e(UZV)=G_{U^Te}(Z)$. By this invariance, homogeneity and continuity of
the Hessian on $GL_2(\mathbb C)$, it suffices to consider
\[
 Z=\begin{pmatrix}1&0\\0&r\\0&0\\0&0\end{pmatrix},\qquad
 e=(c\cos\chi,\,c\sin\chi,\,\nu,\,0)^T,\qquad
 \nu=\sqrt{1-c^2},
\]
with $0<r<1$ and $0<c\leq1$, and the function $G_e$. Put $y=cr$.

Let $H=(h_{ij})\in\mathbb R^{4\times2}$. Along $Z+tH$, the largest
singular value satisfies, at $t=0$,
\[
 \rho_1'=h_{11},\qquad
 \rho_1''=h_{31}^2+h_{41}^2+\frac{h_{12}^2+h_{21}^2+2rh_{12}h_{21}}{1-r^2},
\]
and $(Z+tH)J(Z+tH)^Te$ is a quadratic polynomial in $t$, of norm $y$ at
$t=0$. By homogeneity of $\Theta_q$, its remaining second derivatives at
$(1,y)$ are $\partial_a\partial_b\Theta_q=-y\zeta$ and
$\partial_a^2\Theta_q=y^2\zeta$. The chain rule then gives the Hessian of
$G_e$ at $Z$ as an explicit quadratic form in $H$, with the following
structure.

The variables $(h_{41},h_{42})$ decouple from the others, and their block is
\[
 \begin{pmatrix}\xi-\eta y\cos^2\chi&-\eta c\sin\chi\cos\chi\\
 -\eta c\sin\chi\cos\chi&\eta c\cos^2\chi/r\end{pmatrix}.
\]
Since $\xi>\eta>0$, its diagonal entries are nonnegative, and so is its
determinant $\eta c\cos^2\chi\,(\xi-\eta y)/r$. Hence it is positive
semidefinite.

By homogeneity, $Z$ is in the kernel of the Hessian, so we may subtract
from $H$ a multiple of $Z$ and assume that $h_{11}=0$. In the variables
$(h_{12},h_{21},h_{22},h_{31},h_{32})$, the nonzero entries $m_{ij}$, $i\leq j$,
of the symmetric matrix of the form are
\begin{gather*}
 m_{11}=m_{22}=\tfrac{\xi-\eta y}{1-r^2},\quad
 m_{12}=\tfrac{\xi r-\eta c}{1-r^2},\quad
 m_{14}=-\eta\nu\sin\chi,\quad m_{25}=-\eta\nu\cos\chi,\\
 m_{33}=\zeta c^2,\quad m_{34}=\nu(\eta+\zeta y)\cos\chi,\quad
 m_{35}=\zeta c\nu\sin\chi,\\
 m_{44}=\xi-\tfrac{\eta r}{c}(\cos^2\chi-\nu^2)
 +\zeta r^2\nu^2\cos^2\chi,\quad
 m_{55}=\tfrac{\eta\cos^2\chi}{cr}+\zeta\nu^2\sin^2\chi,\\
 m_{45}=-\bigl(\tfrac\eta c-\zeta r\nu^2\bigr)\sin\chi\cos\chi.
\end{gather*}
The block of $(h_{12},h_{21})$ is positive definite, since its eigenvalues
are $(\xi+\eta c)/(1+r)$ and $(\xi-\eta c)/(1-r)$. Taking the Schur
complement with respect to this block, and then with respect to
$h_{22}$, whose pivot is $\zeta c^2>0$, leaves in the variables
$(h_{31},h_{32})$ the matrix
\[
 \begin{pmatrix}\alpha(u)&\gamma\sin\chi\cos\chi\\
 \gamma\sin\chi\cos\chi&\beta\cos^2\chi\end{pmatrix},
 \qquad u=\cos^2\chi,
\]
where
\[
 \alpha(u)=\xi-\frac{\eta y}{c^2}\bigl(u(1+2\nu^2)-\nu^2\bigr)
 -\frac{\eta^2\nu^2}{\zeta c^2}\,u-\eta^2\nu^2\kappa(1-u).
\]
As a function of $c^2\in[y^2,1]$, the quotient
$(1-c^2)/(\xi^2-\eta^2c^2)$ is decreasing. Therefore
\[
 \beta\geq\frac\eta y-\frac{\eta^2(1-y^2)}{\xi+\eta y}>0.
\]
Hence the $2\times2$ matrix above is positive semidefinite for every
$\chi$ if and only if $\alpha(u)\beta\geq(1-u)\gamma^2$ for all
$u\in[0,1]$. Both sides are affine in $u$, so it is enough to consider
$u=1$ and $u=0$, which are conditions \eqref{eq:II} and \eqref{eq:III}.
\end{proof}

At the exponent $4/3$, both conditions become polynomial inequalities, and
this gives the second main result.

\begin{theorem}\label{thm:Q21}
The functional $F_{1,q}$ is a norm on $\mathbb M_2$ if and only if
$1\leq q\leq4/3$. That is,
\[
 Q_2(1)=\bigl[1,\tfrac43\bigr].
\]
\end{theorem}

\begin{proof}
Since $1\in Q_2(1)$, by Propositions~\ref{prop:interval}
and~\ref{prop:upper} it is enough to show that $4/3\in Q_2(1)$. We verify
the conditions of Lemma~\ref{lem:hessian} for $q=4/3$. Parametrize
\[
 y=\frac{1-t^3}{1+t^3},\qquad 0<t<1,
\]
and put $k=(1+t^4)^{1/4}$. Since $(1-y)/(1+y)=t^3$, we get
\[
 \xi=\frac{1+t}k,\qquad \eta=\frac{1-t}k,\qquad
 \zeta=\frac{(1+t^3)\bigl((1+t^{-2})(1+t^4)-(1-t)^2\bigr)}{6k^5}.
\]
After substitution the fractional powers cancel. The left-hand side of
\eqref{eq:II} is a positive multiple of
\[
 c^2(1+t^4)(t^6+3t^4-4t^3+3t^2+1)
 -(1-t)^2(t^8+t^7+4t^6+2t^5+2t^4+2t^3+4t^2+t+1),
\]
and the left-hand side of \eqref{eq:III} is a positive multiple of
\[
 c^2(3t^4+t^3-4t^2+t+3)-3(1-t)^2(1+t+t^2).
\]
In both expressions the coefficient of $c^2$ is positive, because
$3t^4+3t^2\geq6t^3$ and $3t^4+3\geq6t^2$. Since $c>y$, it suffices to
check that they are positive at $c=y$. There, the first one equals
\[
 \frac{t(1-t)^4\bigl(t^{10}+4t^9+7t^8+12t^7+9t^6+8t^5+9t^4+12t^3+7t^2+4t+1\bigr)}
 {(1+t)^2(1-t+t^2)^2}>0,
\]
and the second one is the product of $(1-t)^2(1+t+t^2)/(1+t^3)^2>0$ and
\[
 (1+t+t^2)(3t^4+t^3-4t^2+t+3)-3(1+t^3)^2=4t(1-t^2)^2>0.
\]
Thus \eqref{eq:II} and \eqref{eq:III} hold, and $F_{1,4/3}$ is a norm.
\end{proof}

\begin{remark}\label{rem:Q21}
Theorem~\ref{thm:Q21} contrasts with Corollary~\ref{cor:p1}, by which
$Q_n(1)=\{1\}$ for every $n\geq3$. In addition, the proof of
Corollary~\ref{cor:csym} applies to every exponent excluded in dimension
two, and gives $c_q^{\rm sym}(m,2)>1$ for all $m\geq2$ and $q>4/3$.
\end{remark}

We next consider the range $1<p<2$. We already know that $Q_2(p)$
is a bounded interval containing $p$, and we now show that it does not
reduce to this point. We use the scalar estimate
in Lemma~\ref{lem:weighted-power} and isolate the term $|\det X|^p$
near rank-one matrices, where its second derivative need not exist.

\begin{proposition}\label{prop:nondeg}
For each $1<p<2$ there exists $\delta_p>0$ such that
$[p,p+\delta_p]\subseteq Q_2(p)$.
\end{proposition}

\begin{proof}
Fix $1<p<2$ and write $B=B_p$. Suppose that the assertion fails.
There exist $q_j\in(p,2)$ with $q_j\to p$ such that
$X\mapsto\tr B(X)^{q_j/p}$ is not convex.
By Lemma~\ref{lem:lines}, homogeneity, and the density of the
simple-spectrum set established in Proposition~\ref{prop:interval},
we can choose $X_j\in GL_2(\mathbb C)$ and $H_j\in\mathbb M_2$
with $\|X_j\|_\infty=\|H_j\|_2=1$, such that $B(X_j)$ has distinct
eigenvalues and the second derivative of $\tr B^{q_j/p}$ along
$X_j+uH_j$ is negative at $u=0$.

Let $r_j=q_j/p$, and denote the larger and smaller eigenvalues of
$B(X_j)$ by $\lambda_j$ and $\mu_j$, respectively. Put
$\theta_j=(\mu_j/\lambda_j)^{r_j-1}$ and choose a unit eigenvector
$v_j$ of $B(X_j)$ associated with $\lambda_j$.
Primes denote derivatives at $u=0$ along $X_j+uH_j$, with
$B_j(u)=B(X_j+uH_j)$.
By Lemma~\ref{lem:weighted-power},
\begin{equation}\label{eq:negative}
 0>\theta_j(\tr B_j)''
       +(1-\theta_j)\lambda_j''
 \geq\theta_j\tr B_j''
       +(1-\theta_j)\langle B_j''v_j,v_j\rangle.
\end{equation}
Passing to a subsequence, we may assume that $X_j\to X_0\neq0$,
$H_j\to H_0$, $v_j\to v_0$ and $\theta_j\to\theta_0\in[0,1]$.
If $B(X_0)>0$, then $\theta_0=1$, since $r_j\to1$.

Suppose that $X_0$ is invertible. Then $B_j''$ converges and
\eqref{eq:negative} implies
$D^2(\tr |X|^p)(X_0)[H_0,H_0]\leq0$, since $\theta_0=1$.
To see that this is impossible, put $c_p=p(p-1)2^{p-2}>0$.
The function $g(x)=|x|^p-c_px^2/2$ is convex on $[-2,2]$.
Consequently $T\mapsto\tr g(T)$ is convex on the Hermitian
matrices with spectrum in $[-2,2]$, by Jensen's inequality in
an eigenbasis of a convex combination. Applying this to the
Hermitian dilation
$\left(\begin{smallmatrix}0&X\\X^*&0\end{smallmatrix}\right)$,
whose eigenvalues are the signed singular values of $X$, shows
that $\tr |X|^p-(c_p/2)\|X\|_2^2$ is convex near $X_0$.
Thus the second derivative is at least $c_p\|H_0\|_2^2=c_p>0$,
a contradiction.

It follows that $X_0$ has rank one. For $X$ in a neighborhood of
$X_0$, let $s>\sigma\geq0$ be its singular values and set
$T(X)=(X^*X+XX^*)/2$.
The functions $s$ and $\sigma^2$ are smooth there. By the
spectral calculus for $2\times2$ Hermitian matrices,
\[
 A(X)=\frac{T(X)-\sigma^2 I_2}{s^2-\sigma^2},
 \qquad B(X)=s^p A(X)+\sigma^p(I_2-A(X)).
\]
Here $0\leq A(X)\leq I_2$ and $\tr A(X)=1$.
Since $\sigma=|\det X|/s$, we obtain
\begin{equation}\label{eq:decomp}
 B(X)=\Sigma(X)+|\det X|^p\Lambda(X),\qquad
 \Sigma=s^p A,\quad \Lambda=s^{-p}(I_2-A),
\end{equation}
where $\Sigma$ and $\Lambda$ are smooth and $\Lambda\geq0$.

Put $t_j=|\det X_j|\to0$ and
$d_j=D(\det)(X_j)[H_j]$.
The Hessian of $z\mapsto |z|^p$ on $\mathbb C\setminus\{0\}$
is bounded below by $p(p-1)|z|^{p-2}$ times the identity,
and its gradient has norm $p|z|^{p-1}$. Hence, for a constant
$C$ independent of $j$,
\[
 (|\det|^p)_j''\geq p(p-1)t_j^{p-2}|d_j|^2-Ct_j^{p-1},
 \qquad |(|\det|^p)_j'|\leq Ct_j^{p-1}.
\]
Differentiating \eqref{eq:decomp} twice, and enlarging $C$ if
necessary, gives the matrix inequality
\[
 B_j''\geq\Sigma_j''+
 p(p-1)t_j^{p-2}|d_j|^2\Lambda_j-Ct_j^{p-1}I_2.
\]
The singular values of $X_j$ are $1$ and $t_j$, so
$t_j^p I_2\leq B(X_j)\leq I_2$ and
$\theta_j\geq t_j^{q_j-p}$. Also $\tr\Lambda_j=1$.
Combining these observations with \eqref{eq:negative}, and
using $\Lambda_j\geq0$, yields
\begin{equation}\label{eq:lower}
 0>R_j+p(p-1)t_j^{q_j-2}|d_j|^2-C_1t_j^{p-1},
\end{equation}
where $C_1$ is independent of $j$ and
\[
 R_j=\theta_j\tr\Sigma_j''
      +(1-\theta_j)\langle\Sigma_j''v_j,v_j\rangle.
\]
Since $R_j$ is bounded and $t_j^{q_j-2}\to\infty$,
we must have $d_j\to0$. It follows that
$D(\det)(X_0)[H_0]=0$, and by continuity
\begin{equation}\label{eq:limit}
 \theta_0\tr\Sigma_0''
 +(1-\theta_0)\langle\Sigma_0''v_0,v_0\rangle\leq0.
\end{equation}

Choose unitaries $U,V$ such that $U^*X_0V=\diag(1,0)$.
Since $D(\det)(X_0)[H_0]=0$, we may write
\[
 U^*(X_0+uH_0)V=
 \begin{pmatrix}1+ua&ub\\uc&0\end{pmatrix},
 \qquad |a|^2+|b|^2+|c|^2=1.
\]
As the determinant is $-u^2bc$ up to a unimodular factor,
$\sigma=O(u^2)$; comparison of Hilbert--Schmidt norms gives
$s^2=1+2u\operatorname{Re}a+u^2+O(u^4)$. In particular,
\begin{equation}\label{eq:sprime}
 (s^p)''=p+p(p-2)(\operatorname{Re}a)^2\geq p(p-1)>0.
\end{equation}

If $B(X_0)>0$, then $\theta_0=1$ and
$\tr\Sigma=s^p$. Thus \eqref{eq:sprime} contradicts
\eqref{eq:limit}.

If $B(X_0)$ is singular, then $X_0$ is a unimodular multiple
of a rank-one orthogonal projection. Indeed, $\|X_0\|_\infty=1$,
so $B(X_0)=(X_0^*X_0+X_0X_0^*)/2$ is the average of two
rank-one orthogonal projections and can be singular only if
their ranges coincide. By unitary conjugation and multiplication
by a unimodular scalar, we may therefore assume that
$X_0=\diag(1,0)$ and choose $U=V=I_2$ in the display above.
Since $v_0$ is a unit eigenvector of $B(X_0)=\diag(1,0)$
for the eigenvalue $1$, its phase may be chosen so that $v_0=e_1$.
Now $T_{22}(X_0+uH_0)=u^2(|b|^2+|c|^2)/2$.
The explicit formula for $\Sigma=s^p(T-\sigma^2 I_2)/(s^2-\sigma^2)$
and $\sigma^2=O(u^4)$ give
$(\Sigma_0'')_{22}=|b|^2+|c|^2$. Hence
\[
 \begin{aligned}
 \langle\Sigma_0''v_0,v_0\rangle
 &= (s^p)''-(|b|^2+|c|^2)\\
 &\geq p+p(p-2)|a|^2-(1-|a|^2)\\
 &= (p-1)+(p-1)^2|a|^2>0.
 \end{aligned}
\]
Together with $\tr\Sigma_0''=(s^p)''>0$, this again contradicts
\eqref{eq:limit}, completing the proof.
\end{proof}

The proof uses the assumption $n=2$ in two places. First,
Lemma~\ref{lem:weighted-power} relies on the fact that $B_p(X)$ has only two
eigenvalues, so that a single weight appears. Second, a nonzero singular
matrix in $\mathbb M_2$ has rank one, and near it the nonsmooth part of
$B_p$ is controlled by the scalar function $|\det X|^p$. For $n\geq3$,
several singular values can tend to zero at different rates, and
\eqref{eq:decomp} has no direct analogue.

Combining the previous results we obtain the description of $Q_2(p)$ in the
intermediate range.

\begin{theorem}\label{thm:Q2}
For each $1<p<2$, there are real numbers $a_p,b_p$ such that
\[
 Q_2(p)=[a_p,b_p],\qquad 1\le a_p\le p<b_p<\infty.
\]
\end{theorem}

\begin{proof}
By Proposition~\ref{prop:Qn}, the set $Q_2(p)$ is closed, bounded and
contains $p$; for this range of $p$, boundedness rests only on
Proposition~\ref{prop:Utn}. It is an interval by
Proposition~\ref{prop:interval}, and it contains $[p,p+\delta_p]$ by
Proposition~\ref{prop:nondeg}.
\end{proof}

The proof does not provide the values of $a_p$ and $b_p$. In particular, it
does not decide whether $p$ is an interior point of $Q_2(p)$, that is,
whether $a_p<p$.

The results for $p=1$ also give information for $p$ close to $1$, because the
sets $Q_n(p)$ depend on $p$ in a closed way.

\begin{proposition}\label{prop:near1}
For every $n\geq2$, the set
$\{(p,q)\in[1,\infty)\times[1,\infty]:q\in Q_n(p)\}$ is closed. Consequently:
\begin{enumerate}
\item[(i)] if $n\geq3$, then $\max Q_n(p)\to1$ as $p\downarrow1$. In
particular, for every $q_1>1$ there is $\varepsilon>0$ such that
$Q_n(p)\subseteq[1,q_1)$ for all $p\in[1,1+\varepsilon)$;
\item[(ii)] the right endpoint $b_p$ of $Q_2(p)$ satisfies
$\limsup_{p\downarrow1}b_p\leq\frac43$;
\item[(iii)] for $1\leq k<n$ there is $\varepsilon>0$ such that
$X\mapsto\|M_p(X)\|_{(k)}$ is not a norm on $\Mn$ for any
$p\in[1,1+\varepsilon)$.
\end{enumerate}
\end{proposition}

\begin{proof}
Fix $X\in\Mn$. The matrix $B_p(X)$ depends continuously on $p$, and hence so
do its eigenvalues and those of $M_p(X)=B_p(X)^{1/p}$. The $\ell^q$-norm of
a vector in $\mathbb R^n$ is jointly continuous in the vector and in
$q\in[1,\infty]$. Therefore $(p,q)\mapsto F_{p,q}(X)$ is continuous on
$[1,\infty)\times[1,\infty]$. For fixed $X,Y\in\Mn$, the set of all $(p,q)$
satisfying the triangle inequality at $(X,Y)$ is then closed, and the set in
the statement is the intersection of these sets.

Let $p_k\downarrow1$ and let $q_k=\max Q_n(p_k)$, which exists because
$Q_n(p_k)$ is closed in $[1,\infty]$ and nonempty. If $q$ is a limit point of
$(q_k)$ in $[1,\infty]$, then $q\in Q_n(1)$ by the first part. For $n\geq3$,
Corollary~\ref{cor:p1} gives $q=1$, which proves (i). For $n=2$,
Theorem~\ref{thm:Q21} gives $q\leq\frac43$, which proves (ii). For (iii),
take a pair $A,B$ as in Theorem~\ref{thm:kyfan}. The Ky Fan $k$-norms of
$M_p(A)$, $M_p(B)$ and $M_p(A+B)$ depend continuously on $p$, so the strict
inequality at $p=1$ persists for $p$ close to $1$.
\end{proof}

By Proposition~\ref{prop:near1}(i), for $n\geq3$ no fixed Schatten norm with
$q>1$ is admissible for all $p$ close to $1$, although $p\in Q_n(p)$ for every
$p$. We do not know whether $b_p\to\frac43$ as $p\downarrow1$.

For matrices of arbitrary size we use a different tool, namely the theory
of o-minimal structures, which we briefly recall; see \cite{vdDries}.
Consider the real field with the exponential function,
\[
 \mathbb R_{\exp}=(\mathbb R,0,1,+,\cdot,<,\exp).
\]
A subset of $\mathbb R^m$ is called \emph{definable} if it can be described
by a formula built from polynomial equations and inequalities with real
coefficients and the function $\exp$, using finitely many logical
connectives (\emph{and}, \emph{or}, \emph{not}) and quantifiers
($\exists x$, $\forall x$) over real variables. A function is definable if
its graph is. For example, the logarithm is definable, because its graph is
$\{(x,z):\exp(z)=x\}$, and so is $(x,r)\mapsto x^r=\exp(r\log x)$ for $x>0$.
It follows from the definition that finite unions, intersections,
complements and projections of definable sets are definable, and that
compositions of definable functions are definable.

We shall use two facts. The first one is Wilkie's theorem \cite{Wilkie}: the
structure $\mathbb R_{\exp}$ is \emph{o-minimal}, that is, every definable
subset of $\mathbb R$ is a finite union of points and intervals. The second
one is the cell decomposition theorem \cite[Chapter~3]{vdDries}. In the
plane, it says that every definable set $S\subseteq\mathbb R^2$ is a finite
disjoint union of cells, where each vertical section
$\{q:(p,q)\in C\}$ of a cell $C$ is empty, a point or an interval. In
particular, the number of connected components of the vertical sections of
$S$ is bounded by the number of cells, independently of $p$.

To apply these facts, we check that the sets $Q_n(p)$ depend on $p$ in a
definable way.

\begin{lemma}\label{lem:definable}
For each fixed $n\geq2$, the set
\[
 \mathcal S_n=\{(p,q)\in(1,2)\times[1,\infty):q\in Q_n(p)\}
\]
is definable in $\mathbb R_{\exp}$.
\end{lemma}

\begin{proof}
Identify $\Mn$ with $\mathbb R^{2n^2}$ using real and imaginary parts.
Addition, multiplication, adjunction, trace, and the condition
$U^*U=I_n$ are given by polynomials in these coordinates. For $A\geq0$ and
$r>0$, the relation $B=A^r$ holds if and only if there exist a unitary
matrix $U$ and nonnegative numbers $\lambda_1,\ldots,\lambda_n$ such that
\[
 A=U\diag(\lambda_1,\ldots,\lambda_n)U^*,\qquad
 B=U\diag(\lambda_1^r,\ldots,\lambda_n^r)U^*,
\]
where $0^r=0$. This is a formula of the type described above, so the map
$(A,r)\mapsto A^r$ is definable. By composition, so is
\[
 (X,p,q)\longmapsto F_{p,q}(X)=\bigl(\tr B_p(X)^{q/p}\bigr)^{1/q}.
\]
Finally, $q\in Q_n(p)$ if and only if
$F_{p,q}(X+Y)\leq F_{p,q}(X)+F_{p,q}(Y)$ for all $X,Y\in\Mn$, which is again a
formula with quantifiers over real variables. Hence $\mathcal S_n$ is
definable.
\end{proof}

\begin{theorem}\label{thm:Qn-finite}
For each integer $n\ge2$ there exists an integer $N_n\ge1$ such that,
for every $p\in(1,2)$,
\[
 Q_n(p)=\bigcup_{j=1}^{k(n,p)}[a_j,b_j],\qquad 1\le k(n,p)\le N_n,
\]
where the intervals, possibly reduced to points, are the connected
components of $Q_n(p)$ and
\[
 1\le a_1\le b_1<a_2\le b_2<\cdots<a_{k(n,p)}\le b_{k(n,p)}<\infty.
\]
\end{theorem}

\begin{proof}
Let $p\in(1,2)$. By Proposition~\ref{prop:Qn}, $\infty\notin Q_n(p)$, so
$Q_n(p)$ is the vertical section of $\mathcal S_n$ over $p$, and it is
nonempty, closed and bounded. By Lemma~\ref{lem:definable} and
o-minimality, it has finitely many connected components, and each of them
is a compact interval or a point. Ordering them gives the stated
representation. By cell decomposition, their number is at most the number
$N_n$ of cells in a decomposition of $\mathcal S_n$, which does not depend
on $p$.
\end{proof}

The proof gives no effective value of $N_n$. For $n=2$ there is exactly one
component and it is nondegenerate, by Theorem~\ref{thm:Q2}.

\begin{remark}\label{rem:parameter}
The same argument controls the changes in the structure of $Q_n(p)$ as $p$
varies. For fixed $n$, the set of all $p\in(1,2)$ for which $Q_n(p)$ is
connected, and the set of those for which it contains a nondegenerate
interval, are described by formulas in terms of $\mathcal S_n$. Hence both
are definable, and they are finite unions of intervals and points.
\end{remark}

For $n\geq3$, the single-weight argument of Proposition~\ref{prop:interval}
is no longer available. By \eqref{eq:weighted-hessian}, in dimension two,
at a fixed invertible matrix with distinct eigenvalues of $M_p(X)$
and along a fixed direction, the set of exponents $q\in[1,\infty)$
with nonnegative second derivative is an interval (if nonempty).
The following example shows that this property fails in $\mathbb M_3$.

\begin{example}\label{ex:obstruction}
Let $p=6$ and consider in $\mathbb M_3$ the line $X+tH$, where
\[
 X=\begin{pmatrix}1&\frac1{10}&0\\0&0&0\\0&0&\frac1{50}\end{pmatrix},\qquad
 H=\begin{pmatrix}0&1&0\\0&0&0\\0&0&\frac i2\end{pmatrix}.
\]
All the matrices on this line are block diagonal, with a $2\times2$ and a
$1\times1$ block. Put $x=\frac1{10}+t$ and $s=\sqrt{1+x^2}$. The
$2\times2$ block has rank one, with $|\cdot|=sP_R$ and $|\cdot^*|=sP_L$ for two
rank-one projections satisfying $\tr(P_LP_R)=s^{-2}$. Therefore the
eigenvalues of $M_6(X+tH)$ are
\[
 s\Bigl(\frac{1+s^{-1}}2\Bigr)^{1/6},\qquad
 s\Bigl(\frac{1-s^{-1}}2\Bigr)^{1/6},\qquad
 \sqrt{\tfrac1{2500}+\tfrac{t^2}4}.
\]
They are positive, distinct and smooth near $t=0$. For
$f_q(t)=F_{6,q}(X+tH)$, evaluating the derivatives of these expressions
gives
\[
 \frac{f_1''(0)}{f_1(0)}\approx4.044,\qquad
 \frac{f_2''(0)}{f_2(0)}\approx-0.340,\qquad
 \frac{f_6''(0)}{f_6(0)}\approx0.980.
\]

By homogeneity, for all sufficiently small $\varepsilon>0$ the pair
$X+\varepsilon H$, $X-\varepsilon H$ satisfies the triangle inequality for
$q=1$ and $q=6$ but violates it for $q=2$. The matrix $X$ is singular, but
$B_6$ is a polynomial in the real and imaginary parts of the entries and
$B_6(X)>0$, so the signs persist at nearby invertible matrices. This does not
show that $Q_3(6)$ is disconnected, since $1\notin Q_3(6)$ by
Theorem~\ref{thm:ext}(2). It only shows that the pointwise argument of
Proposition~\ref{prop:interval} does not extend to higher dimensions.
\end{example}

The problem of determining all the pairs $(p,q)$ for which $F_{p,q}$ is a
norm is also posed in \cite[Section~6, Question~1]{Eriksson}. The previous
results suggest the following questions.

\begin{problem}\label{prob:Qn}
\begin{enumerate}
\item[(a)] Let $n\geq3$ and $p\neq2$. Is $Q_n(p)$ an interval, as in the case
$n=2$? For $1<p<2$ it has finitely many connected components by
Theorem~\ref{thm:Qn-finite}. Can there be more than one?
\item[(b)] Does there exist $p\in(1,2)$ such that $Q_3(p)$ is a single
nondegenerate interval?
\item[(c)] Let $n\geq2$ and $1<p<2$. Is the trace norm admissible, that is,
does $1\in Q_n(p)$ hold? This question was raised by Eriksson
\cite[Section~6, Question~1]{Eriksson}. For $n=2$ it is equivalent to
$a_p=1$ in Theorem~\ref{thm:Q2}.
\end{enumerate}
\end{problem}

\section*{Methodology}
In the preparation of this manuscript, the authors used Claude (Anthropic,
model Claude Opus 5.6) to improve the clarity and readability of the
exposition, to assist in identifying relevant bibliographic references, and
to assist in developing and checking some of the arguments, examples and
computations. All the references, arguments, examples and computations were
independently verified by the authors. The authors take full responsibility
for the originality, mathematical correctness, and accuracy of the entire
manuscript, including all statements, proofs, and bibliographic references.

\section*{Funding}
The first author was partially supported by grant PI-UNRN 2025 40-B-1289.

\section*{Conflict of Interest}
The authors declare that they have no conflicts of interest.

\section*{Author Contributions}
All authors contributed equally to the development of the mathematical
results and the preparation of the manuscript. All authors have read and
approved the final version of the manuscript.

\end{document}